\documentclass[11pt,a4paper]{article}
\usepackage{lmodern}
\usepackage[a4paper,margin=29mm]{geometry}
\usepackage{amsmath,amssymb,amsthm,mathtools}
\usepackage{array}
\usepackage{needspace}
\usepackage[hidelinks]{hyperref}
\newcommand{\paperkeywords}{Blanchfield pairing, Goldschmidt pairing, Burau representation, Levine–Tristram signature, positive 3-braid knots, topological 4-genus}
\hypersetup{
  pdftitle={Blanchfield pairings from the Burau representation and the topological slice genus of positive 3-braid knots},
  pdfauthor={Koki Yanagida},
  pdfsubject={Integral Blanchfield pairings and signature jumps},
  pdfkeywords={\paperkeywords}
}
\providecommand{\pid}[1]{\ignorespaces}
\theoremstyle{definition}
\newtheorem{theorem}{Theorem}[section]
\newtheorem{introtheorem}{Theorem}

\newtheorem{proposition}[theorem]{Proposition}
\newtheorem{lemma}[theorem]{Lemma}
\newtheorem{corollary}[theorem]{Corollary}
\theoremstyle{remark}
\newtheorem{remark}[theorem]{Remark}
\numberwithin{equation}{section}
\title{Blanchfield pairings from the Burau representation and the topological slice genus of positive 3-braid knots}
\author{Koki Yanagida\\
  {\small Department of Mathematics, Information Science and Engineering}\\
  {\small Faculty of Science and Engineering, Saga University}\\
  {\small\href{mailto:yngdk127@cc.saga-u.ac.jp}{\texttt{yngdk127@cc.saga-u.ac.jp}}}}
\date{}
\begin{document}
\maketitle
\begin{abstract}
\pid{GB1-316}
For a knot presented as a closed braid, we identify its integral Blanchfield pairing with $-(1-t^{-1})$ times Goldschmidt's pairing.
Under suitable hypotheses, we use this identification to compute Levine--Tristram signature jumps from the angular derivative of the reduced Burau matrix.
As an application, we construct infinitely many positive 3-braid knots whose topological 4-genus exceeds the maximum signature bound by one.
\par\smallskip
{\raggedright
\par}
\end{abstract}

\section{Introduction}\label{sec:introduction}

\pid{GB1-300}
If a knot $K$ is the closure of a braid $\gamma$ in the $n$-strand braid group $B_n$, then the Burau matrix of $\gamma$ determines the Alexander polynomial $\Delta_K$~\cite[Chapter~3]{Bir}.
From the unreduced Burau matrix $U_\gamma$, Goldschmidt obtained a presentation of the integral Alexander module~\cite[Theorem~1]{G} and constructed a $(-t)$-Hermitian pairing $\operatorname{Go}_\gamma$ on it~\cite[Theorem~2]{G}.
He suggested that $(1-t^{-1})\operatorname{Go}_\gamma$ should be the Blanchfield pairing of $K$~\cite[p.~277]{G}.

\pid{GB1-309}
The Blanchfield pairing $\operatorname{Bl}_K$~\cite{Bl} is a nonsingular Hermitian pairing on the Alexander module with values in $\mathbb{Q}(t)/\Lambda$, where $\Lambda=\mathbb{Z}[t^{\pm1}]$.
Its isometry class determines the $S$-equivalence class of an integral Seifert matrix for $K$~\cite{Kea,Tro73}, and Goldschmidt observed that, if his suggestion holds, this class can be computed from $U_\gamma$~\cite[p.~277]{G}.

\pid{GB1-301}
His suggestion remained unproved; Hillman noted that the relation was unclear~\cite[Section~14.6, p.~319]{Hill}.
Collinet and Guillot constructed a Witt-ring-valued link invariant from the Burau representation and the Maslov index~\cite{CG}, and Bourrigan observed that over $\mathbb{Q}(t)$ it corresponds to the Witt class of the rational Blanchfield pairing~\cite[Section~I.D, p.~27]{B}.
This class is coarser than the rational isometry class, which in turn does not determine the integral Alexander module~\cite[Lemma~7.1]{Mou}.
Thus one needs the integral pairing $\operatorname{Bl}_K$ itself.

\begin{introtheorem}[Theorem~\ref{thm:comparison}]\label{thm:intro-A}
\pid{GB1-302}
Let $n\ge2$, and let $\gamma\in B_n$ be a braid whose closure $K$ is a knot.
With the orientation and duality conventions of Section~\ref{sec:preliminaries}, the isomorphism in~\eqref{eq:alexander-iso} is an isometry from $-(1-t^{-1})\operatorname{Go}_\gamma$ to $\operatorname{Bl}_K$.
\end{introtheorem}

\pid{GB1-311}
It follows from Theorem~\ref{thm:intro-A} that if the closures of $\gamma,\zeta\in B_n$ are knots and $U_\gamma=U_\zeta$, then their integral Seifert matrices are $S$-equivalent (Corollary~\ref{cor:s-equivalence} and Remark~\ref{rem:s-equivalence}).

\pid{GB1-303}
The pairing $\operatorname{Bl}_K$ also determines the Levine--Tristram signature $\sigma_K$ on the unit circle $S^1$~\cite{Lev69,Tri} and its jumps at the roots of $\Delta_K$: Kearton recovered the Milnor signatures from it~\cite[Section~9]{Kea79}, Levine expressed each jump as the signature of a local form~\cite[Theorem~2.3]{Lev}, and Borodzik, Conway, and Politarczyk computed it from the local Blanchfield pairing~\cite[Proposition~5.11]{BCP-I}; see also~\cite[Section~4]{ConSurvey}.
Applying these results to a given knot requires an explicit description of $\operatorname{Bl}_K$ or its local form.

\pid{GB1-304}
Gambaudo and Ghys related the nonadditivity of the signature under braid multiplication to the Meyer cocycle of the Burau representation~\cite{GG}.
Using Theorem~\ref{thm:intro-A}, we compute the jumps from the reduced Burau matrix $M_\gamma(t)$ of a single braid and its first derivative.

\pid{GB1-312}
The formula uses the angular derivative $\dot M_\gamma(\omega)=\frac{d}{ds}M_\gamma(\omega e^{is})\big|_{s=0}$ and a skew-Hermitian matrix $\Omega(t)$ that comes from the Squier form~\cite{Sq} and depends only on $n$ (Section~\ref{subsec:reduced-presentation}).
Let $\sigma_K^\pm(\omega)=\lim_{s\downarrow0}\sigma_K(\omega e^{\pm is})$; at a root $\omega$ of $\Delta_K$, $\sigma_K(\omega)$ is the unaveraged value (Section~\ref{subsec:signatures}).

\begin{introtheorem}[Theorem~\ref{thm:regular-points}]\label{thm:intro-B}
\pid{GB1-305}
Let $n\ge2$, let $\gamma\in B_n$ be a braid whose closure $K$ is a knot, and let $\omega\in S^1$ satisfy $\omega^n\ne1$.
On the eigenspace $V_\omega=\ker(I-M_\gamma(\omega))$, the form
\[
\Gamma_\omega(\mathbf x,\mathbf y)
=\mathbf x^*\Omega(\omega)\dot M_\gamma(\omega)\mathbf y
\qquad(\mathbf x,\mathbf y\in V_\omega)
\]
is Hermitian.
If $\Gamma_\omega$ is nondegenerate, then
\[
\sigma_K^\pm(\omega)=\sigma_K(\omega)\pm\operatorname{sign}\Gamma_\omega.
\]
\end{introtheorem}

\pid{GB1-313}
By Theorem~\ref{thm:regular-points}, if $\omega^n\ne1$ and $\omega$ is a simple root of $\Delta_K$, then $\Gamma_\omega$ is nondegenerate.
In the nondegenerate case, the residue form of the local Blanchfield pairing is isometric to $-\Gamma_\omega$, and Livingston's jump function~\cite{L20} is $j_K(\omega)=\bigl(\sigma_K^+(\omega)-\sigma_K^-(\omega)\bigr)/2=\operatorname{sign}\Gamma_\omega$.

\pid{GB1-306}
The maximum signature $\widehat\sigma(K)=\max\{|\sigma_K(\omega)| : \omega\in S^1,\ \Delta_K(\omega)\ne0\}$ also bounds the topological 4-genus $g_4^{\mathrm{top}}(K)$, defined using locally flat surfaces: $\widehat\sigma(K)/2\le g_4^{\mathrm{top}}(K)$~\cite{P}.
Equality holds for many 3-braid knots, including the torus knots $T(3,m)$ with $m\ge4$ and $3\nmid m$~\cite[Theorem~1]{BBL} and infinitely many strongly quasipositive 3-braid knots~\cite[Theorem~1.1]{BLMT}.
Baader, Lewark, Misev, and Tru\"ol asked whether equality holds for every strongly quasipositive 3-braid knot, or at least for every positive 3-braid knot~\cite[Question~4.1]{BLMT}.

\pid{GB1-314}
Using Theorem~\ref{thm:intro-B} and Livingston's bound~\cite[Corollary~21]{L20}, which also applies to $g_4^{\mathrm{top}}$ (Section~\ref{subsec:genus-lower-bound}), we show that equality can fail even for positive 3-braid knots.

\begin{introtheorem}[Theorem~\ref{thm:application}]\label{thm:intro-C}
\pid{GB1-307}
Let $a=\sigma_1$ and $b=\sigma_2$ be the standard generators of $B_3$.
For every integer $h\ge1$, the closure $K_h$ of the positive 3-braid $\gamma_h=(ba^2b)^{6h}a^{12h-9}b^9$ is a knot.
These knots are pairwise distinct and satisfy
\[
\widehat\sigma(K_h)=24h,\qquad g_4^{\mathrm{top}}(K_h)=12h+1.
\]
Thus $g_4^{\mathrm{top}}(K_h)-\widehat\sigma(K_h)/2=1$.
\end{introtheorem}

\subsection{Notation and conventions}\label{subsec:notation}

\pid{GB2-001}
We use the following involutions on coefficient rings.
An involution on a ring $R$ with identity is an additive map $a\mapsto\bar a$ satisfying $\overline{ab}=\bar b\,\bar a$ and $\bar{\bar a}=a$.
On the integral group ring $\mathbb Z[G]$ of a group $G$, we use the involution obtained by extending $g\mapsto g^{-1}$ by $\mathbb Z$-linearity.
For a commutative domain $R$ with involution, we write $\operatorname{Frac}R$ for its field of fractions and extend the involution to this field.

\pid{GB1-200}
The involution on the group ring $\Lambda=\mathbb Z[t^{\pm1}]$ is determined by $\bar t=t^{-1}$, and the involution on $\mathbb C$ is complex conjugation.

\pid{GB2-011}
We use bold column vectors for coordinates in free modules over a commutative ring and represent homomorphisms by matrices acting on the left.
We write $\operatorname{Mat}_m(R)$ for the set of $m\times m$ matrices over $R$ and $I_m$ for the identity matrix, or $I$ when its size is clear.
For a matrix $A$, let $\overline A$ denote its entrywise conjugate and $A^T$ its transpose.
The adjoint of $A$ is $A^*=\overline A^{\,T}$.
We call $A$ Hermitian if $A^*=A$ and skew-Hermitian if $A^*=-A$.

\pid{GB1-201}
For a matrix $W\in\operatorname{Mat}_m(R)$ over a commutative ring $R$, we write
\[
\operatorname{coker}_RW=R^m/WR^m
\]
for its cokernel and $[\mathbf x]$ for the class of $\mathbf x\in R^m$ in this quotient.

\pid{GB1-004}
Unless otherwise stated, modules are left modules.
If $N$ is a left module over a ring $R$ with involution, its conjugate module $N^{\mathrm{op}}$ is the right $R$-module with the same underlying abelian group and right action
\[
x\cdot a=\bar a\,x\qquad(a\in R,\ x\in N).
\]
When $R$ is commutative, we also regard this as a left $R$-module by setting $a\cdot x=x\cdot a=\bar a\,x$.

\subsection{Use of generative AI}\label{subsec:ai-use}
The author used ChatGPT and Claude to search the literature and to draft and revise the manuscript. Discussions with ChatGPT about the signature jump were helpful in searching for the counterexamples in Theorem C. The author takes full responsibility for the content of this paper.

\section{Twisted homology of 0-surgery and the Blanchfield pairing}\label{sec:preliminaries}

\pid{GB2-021}
We recall the definition of the Blanchfield pairing using 0-surgery on a knot.

\subsection{Homology and cohomology with twisted coefficients}\label{subsec:twisted-homology}

\pid{GB2-029}
Let $X_K$ be the closed 3-manifold obtained by 0-surgery on an oriented knot $K\subset S^3$. Orient $X_K$ by extending the orientation of the knot exterior.
Write $\pi=\pi_1(X_K)$, and let $\varepsilon_K:\pi\to\langle t\rangle$ be the homomorphism that sends a positive meridian (one with linking number $+1$ with $K$) to $t$.
We use the same notation for the induced map $\mathbb Z[\pi]\to\Lambda$ of group rings.

\pid{GB2-026}
The deck transformations make the cellular chain complex $C_*(\widetilde X_K)$ of the universal cover a complex of free left $\mathbb Z[\pi]$-modules.
For a $\Lambda$-module $N$, define a right action by $x\cdot g=\varepsilon_K(g)x$ and set
$C_*(X_K;N)=N\otimes_{\mathbb Z[\pi]}C_*(\widetilde X_K)$.
The inclusion of the knot exterior induces an isomorphism on first homology with coefficients in $\Lambda$~\cite[Section~2.5]{BF}.
Thus $H_1(X_K;\Lambda)$ is the Alexander module of $K$, a finitely generated torsion $\Lambda$-module~\cite[Chapter~6]{Lic}, \cite[Section~1.2]{FP}.

\pid{GB2-003}
Following Miller and Powell~\cite[Sections~4.1--4.2]{MP}, we use the conjugate module of Section~\ref{subsec:notation} to define the cochain groups and the coboundary by
\begin{equation}\label{eq:conjugate-cochains}
 C^q(X_K;N)=\operatorname{Hom}_\Lambda(C_q(X_K;\Lambda),N)^{\mathrm{op}},
 \qquad (\partial^*\xi)(c)=\xi(\partial c).
\end{equation}
A cochain $\xi$ is $\Lambda$-linear in the chain variable, and the scalar action on cochains is given by $(a\xi)(c)=\bar a\,\xi(c)$.
For a chain $c$ in the universal cover, we write $\xi(c)=\xi(1\otimes c)$.
Evaluation of a cocycle on a cycle induces the map $(\operatorname{ev}[\xi])([c])=\xi(c)$.

\subsection{The Blanchfield pairing}\label{subsec:blanchfield}

\pid{GB2-027}
We define the Poincar\'e duality map $\operatorname{PD}:H^2(X_K;\Lambda)\to H_1(X_K;\Lambda)$ by the cap product with the fundamental class $[X_K]$.
Let $D_{21}$ be the $(2,1)$ component of an equivariant diagonal approximation on the universal cover~\cite[p.~108]{Bro}, \cite[Section~2.2]{MP}.
Given a lift $\widetilde z$ of an integral 3-chain $z$, write $D_{21}(\widetilde z)=\sum_i c_i''\otimes c_i'$.
For a 2-cochain $\xi\in C^2(X_K;\Lambda)$, our convention for the cap product is
\begin{equation}\label{eq:cap-product}
 \xi\frown z=\sum_i\overline{\xi(c_i'')}\otimes c_i'\in C_1(X_K;\Lambda).
\end{equation}

\pid{GB2-019}
With coefficients in the field of fractions $\mathbb Q(t)$, we have
\begin{equation}\label{eq:rational-acyclic}
H_i(X_K;\mathbb Q(t))=H^i(X_K;\mathbb Q(t))=0\qquad(i\in\mathbb Z).
\end{equation}
Thus the Bockstein homomorphism
$\operatorname{BS}:H^1(X_K;\mathbb Q(t)/\Lambda)\to H^2(X_K;\Lambda)$
associated to the short exact sequence $0\to\Lambda\to\mathbb Q(t)\to\mathbb Q(t)/\Lambda\to0$ is an isomorphism~\cite[Section~4.4]{MP}.

\pid{GB2-004}
Following Levine~\cite[Section~5, p.~14]{Lev77}, we use the inverse Bockstein to define the Blanchfield pairing of $K$~\cite{Bl} by
\begin{equation}\label{eq:blanchfield-homological}
\begin{aligned}
\operatorname{Bl}_K:H_1(X_K;\Lambda)\times H_1(X_K;\Lambda)
 &\longrightarrow\mathbb Q(t)/\Lambda,\\
\operatorname{Bl}_K(x,y)&=(\operatorname{ev}\circ\operatorname{BS}^{-1}\circ\operatorname{PD}^{-1})(x)(y).
\end{aligned}
\end{equation}
The pairing is conjugate-linear in $x$ and linear in $y$. It is nonsingular and Hermitian~\cite[Corollary~1.6]{FP}.

\section{Comparing the Blanchfield and Goldschmidt pairings}\label{sec:comparison}

\pid{GB3-042}
Fix $n\ge2$ and a braid $\gamma\in B_n$ whose closure is a knot $K$.
The chain complex of the 0-surgery $X_K$ gives a presentation of the Alexander module in terms of the Burau matrix. We use these coordinates to compare $\operatorname{Bl}_K$ with $-(1-t^{-1})\operatorname{Go}_\gamma$ (Theorem~\ref{thm:comparison}).

\subsection{Handles and cellular chains for 0-surgery on a braid closure}\label{subsec:chain-comparison}

\pid{GB3-001}
The exterior of the union of $K$ and the braid axis is the mapping torus of a disk with $n$ holes. Take the positive meridians $x_1,\ldots,x_n$ of the holes as a free basis for the fundamental group $F$ of the fiber.
For each standard generator $\sigma_i$, the left Artin action of $B_n$ on $F$~\cite[Chapter~1]{Bir} is given by
\begin{equation}\label{eq:artin-action}
\sigma_i(x_i)=x_ix_{i+1}x_i^{-1},\qquad
\sigma_i(x_{i+1})=x_i,\qquad
\sigma_i(x_j)=x_j\quad(j\ne i,i+1).
\end{equation}
Our convention for products is $(\gamma\zeta)(x)=\gamma(\zeta(x))$.

\pid{GB3-007}
Write $\gamma(x_i)=w_ix_{\tau(i)}w_i^{-1}$.
Since the closure is a knot, the permutation $\tau$ is an $n$-cycle. Set $i_j=\tau^{j-1}(1)$.
The preferred longitude is oriented along $K$ and has linking number zero with $K$.
Following~\cite[Proposition~5.5]{YanagidaIAR26}, choose a word $\lambda\in F$ representing this longitude and words $z_i\in F$ satisfying the following relations in $F$.
\begin{equation}\label{eq:longitude-word}
z_1\in\langle x_1\rangle,\qquad
z_{i_{j+1}}=z_{i_j}w_{i_j}\ (1\le j<n),\qquad
z_{i_n}w_{i_n}=x_1^{-1}\lambda.
\end{equation}

\pid{GB3-201}
Set $r_i=x_i\gamma(x_i)^{-1}$ for $1\le i\le n$ and $r_{n+1}=\lambda$. The handle decomposition in~\cite[Propositions~5.2, 5.4, 5.5 and Theorem~3.8]{YanagidaIAR26} describes how the two 3-cells are attached and gives the following presentation of the fundamental group
\begin{equation}\label{eq:braid-group-presentation}
\pi=\pi_1(X_K)=\langle x_1,\ldots,x_n\mid r_1,\ldots,r_{n+1}\rangle.
\end{equation}
Choose a basepoint $\ast$ in the unique 0-handle.
In degree two the fundamental crossed complex is the free crossed $F$-module on $\rho_1,\ldots,\rho_{n+1}$ with $\partial_2\rho_j=r_j$. In degree three it is the free $\mathbb Z[\pi]$-module on $c_A,c_K$.
The cell $c_A$ comes from the filling that restores the braid axis, and $c_K$ comes from 0-surgery on the knot.
Writing $w\cdot\rho$ for the action of $F$, we have
\begin{align}
\partial_3c_A
&=\prod_{i=1}^n\bigl(\gamma(x_1\cdots x_{i-1})\cdot\rho_i\bigr),
\label{eq:crossed-boundary-axis}\\
\partial_3c_K
&=\rho_{n+1}^{-1}
\Bigl(\prod_{j=1}^n z_{i_j}\cdot\rho_{i_j}\Bigr)
\bigl((x_1^{-1}\lambda)\cdot\rho_{n+1}\bigr).
\label{eq:crossed-boundary-knot}
\end{align}
The factors in \eqref{eq:crossed-boundary-axis} are ordered by increasing $i$. In the product in \eqref{eq:crossed-boundary-knot}, they follow the cycle $i_1,\ldots,i_n$.
\begin{proposition}[Cellular chain complex of the universal cover]\label{prop:chain-complex}

\pid{GB3-403}
Lifts of the handles give bases for the free left $\mathbb Z[\pi]$-modules of $C_*(\widetilde X_K)$. Denote them by $\ast$ in degree $0$, $e_1,\ldots,e_n$ in degree $1$, $f_1,\ldots,f_{n+1}$ in degree $2$, and $c_A,c_K$ in degree $3$.
Here $e_i$ corresponds to $x_i$, and $f_j$ to $\rho_j$. The boundary maps are
\begin{equation}\label{eq:universal-boundaries}
\begin{alignedat}{2}
\partial_1 e_i&=(x_i-1)\ast,
&\qquad \partial_2 f_j&=\sum_{i=1}^n\frac{\partial r_j}{\partial x_i}\,e_i,\\
\partial_3 c_A&=\sum_{i=1}^n\gamma(x_1\cdots x_{i-1})\,f_i,
&\qquad \partial_3 c_K&=\sum_{j=1}^n z_{i_j}f_{i_j}+(x_1^{-1}\lambda-1)\,f_{n+1}.
\end{alignedat}
\end{equation}
We take the Fox derivatives~\cite{Fox} in $F$ and then map the coefficients to $\mathbb Z[\pi]$.

\end{proposition}
\begin{proof}
\pid{GB3-031}
Semiabelianization of the free crossed complex gives the cellular chain complex of the universal cover~\cite[Section~7.4 and Proposition~8.4.2]{BHS11}.
The Fox derivatives of the relators give the boundary in degree two. For the boundary in degree three, replace products in~\eqref{eq:crossed-boundary-axis} and~\eqref{eq:crossed-boundary-knot} by sums and the action of $F$ by coefficients in $\mathbb Z[\pi]$~\cite[Section~2.3, p.~473]{Tro62}.
\end{proof}

\subsection{A presentation of the Alexander module from the Burau matrix}\label{subsec:alexander}

\pid{GB2-031}
We also use $\varepsilon_K$ for the composite of $F\to\pi$ with $\varepsilon_K$ and for its extension to the group ring.
Since $\varepsilon_K(x_i)=t$, the unreduced Burau matrix of a braid $\zeta\in B_n$ is given by
$ (U_\zeta)_{ij}=\varepsilon_K\bigl(\frac{\partial\zeta(x_j)}{\partial x_i}\bigr)$~\cite[Chapter~3]{Bir}.
The matrix $U_{\sigma_i}$ is the identity except for the diagonal block in rows and columns $i,i+1$, which is $\left(\begin{smallmatrix}1-t&1\\t&0\end{smallmatrix}\right)$. With this convention,
\begin{equation}\label{eq:burau-product}
U_{\gamma\zeta}=U_\gamma U_\zeta\qquad(\gamma,\zeta\in B_n).
\end{equation}

\pid{GB3-207}
Set $P_\gamma=I-U_\gamma$, $\mathbf v=(1,t,\ldots,t^{n-1})^T$, and $\mathbf1=(1,\ldots,1)^T$.
The generator matrices and the product formula give
\begin{equation}\label{eq:burau-invariant-vectors}
P_\gamma\mathbf v=0,\qquad \mathbf1^TP_\gamma=0.
\end{equation}
Set
\begin{equation}\label{eq:longitude-coefficients}
\mathbf q=(q_1,\ldots,q_n)^T,\qquad q_i=\varepsilon_K(z_i),\qquad
\mathbf k=\frac{\mathbf q-\mathbf v}{1-t^{-1}}.
\end{equation}
Each $q_i$ is a power of $t$, so $\mathbf q(1)=\mathbf v(1)$ and $\mathbf k\in\Lambda^n$.
\begin{proposition}[Chain complex over $\Lambda$]\label{prop:lambda-chain-complex}

\pid{GB3-102}
In the bases of Proposition~\ref{prop:chain-complex}, the cellular chain complex over $\Lambda$ is
\[
0\longrightarrow\Lambda^2\xrightarrow{\partial_3}\Lambda^{n+1}
\xrightarrow{\partial_2}\Lambda^n\xrightarrow{\partial_1}\Lambda\longrightarrow0
\]
with boundary maps
\begin{equation}\label{eq:zero-surgery-boundaries}
\partial_1=(t-1)\mathbf1^T,\qquad
\partial_2=\begin{pmatrix}P_\gamma&P_\gamma\mathbf k\end{pmatrix},\qquad
\partial_3=\begin{pmatrix}\mathbf v&\mathbf q\\0&t^{-1}-1\end{pmatrix}.
\end{equation}
\end{proposition}
\begin{proof}
\pid{GB3-009}
Applying $\varepsilon_K$ to~\eqref{eq:universal-boundaries} gives $\partial_1$, $\partial_3$, and the first $n$ columns of $\partial_2$.
For the column corresponding to the longitude, the identities $\partial_2\partial_3c_K=0$ and $P_\gamma\mathbf v=0$ give
\[
(1-t^{-1})\partial_2f_{n+1}
=P_\gamma\mathbf q=(1-t^{-1})P_\gamma\mathbf k.
\]
Cancelling $1-t^{-1}$ gives $\partial_2f_{n+1}=P_\gamma\mathbf k$, so $\operatorname{im}\partial_2=\operatorname{im}P_\gamma$.
\end{proof}

\pid{GB3-002}
It follows that $H_1(X_K;\Lambda)=\ker\mathbf1^T/\operatorname{im}P_\gamma$.
Let $\mathbf e_1,\ldots,\mathbf e_n$ be the standard basis of $\Lambda^n$. Define $E:\Lambda^{n-1}\to\ker\mathbf1^T$ and $L:\Lambda^{n-1}\to\Lambda^n$ by
\[
E=(\mathbf e_1-\mathbf e_2,\ldots,\mathbf e_{n-1}-\mathbf e_n),
\qquad L\mathbf x=\binom{\mathbf x}{0}.
\]
The columns of $E$ form a basis for $\ker\mathbf1^T$. Since $P_\gamma\mathbf v=0$ and the last entry of $\mathbf v$ is a unit, $\operatorname{im}P_\gamma=\operatorname{im}(P_\gamma L)$.
The square matrix $W_\gamma$ of size $n-1$ defined by $EW_\gamma=P_\gamma L$ has entries
\begin{equation}\label{eq:integral-presentation}
(W_\gamma)_{ij}=\sum_{k=1}^i(P_\gamma)_{kj}
\qquad(1\le i,j\le n-1).
\end{equation}
In the basis given by the columns of $E$, the Burau presentation of the Alexander module~\cite[Theorem~1 and Section~3]{G} gives the isomorphism
\begin{equation}\label{eq:alexander-iso}
\iota_\gamma:\operatorname{coker}_\Lambda W_\gamma\longrightarrow H_1(X_K;\Lambda),
\qquad [\mathbf x]\longmapsto[E\mathbf x].
\end{equation}
In particular, the determinant $\det W_\gamma$ of this square presentation matrix agrees with $\Delta_K(t)$ up to a unit and is nonzero.

\subsection{The Goldschmidt pairing and the comparison theorem}\label{subsec:goldschmidt}

\pid{GB3-405}
Goldschmidt's matrix $S\in\operatorname{Mat}_n(\Lambda)$~\cite[Section~2]{G} satisfies
\[
 S_{ij}=\begin{cases}1+t&i=j,\\t&i<j,\\1&i>j\end{cases}
 \qquad S^*=t^{-1}S,\qquad U_\gamma^*SU_\gamma=S.
\]
The restriction of its sesquilinear form to $\ker\mathbf1^T$ gives the Squier form~\cite{Sq} after a change of variable and multiplication by a scalar~\cite[p.~279]{G}.
Row $j$ of $E^*S$ is $t\mathbf e_j^T-\mathbf e_{j+1}^T$, so $E^*SL$ is upper triangular with diagonal entries $t$.

Since $EW_\gamma=P_\gamma L$, the vector $LW_\gamma^{-1}\mathbf y$ is a preimage of $E\mathbf y$ under $P_\gamma$ over $\mathbb Q(t)$.
With this choice of preimage, the Goldschmidt pairing~\cite[Sections~4 and~5]{G} takes the form
\begin{equation}\label{eq:goldschmidt-matrix}
\begin{aligned}
\operatorname{Go}_\gamma:\operatorname{coker}_\Lambda W_\gamma\times\operatorname{coker}_\Lambda W_\gamma
&\longrightarrow\mathbb Q(t)/\Lambda,\\
\operatorname{Go}_\gamma([\mathbf x],[\mathbf y])
&=(E\mathbf x)^*S(LW_\gamma^{-1}\mathbf y)+\Lambda.
\end{aligned}
\end{equation}
This pairing is $(-t)$-Hermitian~\cite[Theorem~2]{G}. Since $\overline{1-t^{-1}}=-t(1-t^{-1})$, the pairing $-(1-t^{-1})\operatorname{Go}_\gamma$ is Hermitian.
\begin{theorem}[Integral comparison, Theorem~\ref{thm:intro-A}]\label{thm:comparison}

\pid{GB3-006}
Let $n\ge2$, and let $\gamma\in B_n$ be a braid whose closure $K=\widehat\gamma$ is a knot.
The isomorphism $\iota_\gamma$ in~\eqref{eq:alexander-iso} is an isometry from $-(1-t^{-1})\operatorname{Go}_\gamma$ to $\operatorname{Bl}_K$. Thus for all $\mathbf x,\mathbf y\in\Lambda^{n-1}$,
\begin{equation}\label{eq:integral-comparison}
\operatorname{Bl}_K([E\mathbf x],[E\mathbf y])
=-(1-t^{-1})\operatorname{Go}_\gamma([\mathbf x],[\mathbf y])
\quad\text{in }\mathbb Q(t)/\Lambda.
\end{equation}
\end{theorem}
We prove Theorem~\ref{thm:comparison} in Section~\ref{subsec:comparison-proof}.

\begin{corollary}[Burau matrices and Blanchfield pairings]\label{cor:s-equivalence}

\pid{GB3-016}
Let $\gamma,\zeta\in B_n$ be braids whose closures are knots.
If $U_\gamma=U_\zeta$ in the same basis and with the same convention for products, then the integral Blanchfield pairings of their closures are isometric.
\end{corollary}
\begin{proof}
\pid{GB3-017}
Since $U_\gamma=U_\zeta$, we have $W_\gamma=W_\zeta$, and $E,S,L$ depend only on the number of strands. The result now follows from~\eqref{eq:goldschmidt-matrix} and Theorem~\ref{thm:comparison} applied to both closures.
\end{proof}

\begin{remark}[$S$-equivalence]\label{rem:s-equivalence}
\pid{GB3-225}
Under the hypotheses of Corollary~\ref{cor:s-equivalence}, the integral Seifert matrices of the two closures are $S$-equivalent~\cite[Theorem~8.1, case $q=1$]{Kea}, \cite{Tro73}.
\end{remark}

\subsection{Proof of the comparison theorem}\label{subsec:comparison-proof}

\pid{GB3-300}
We first express inverse Poincar\'e duality in terms of the matrix $S$ from the Goldschmidt pairing. The resulting cocycle gives the Blanchfield pairing by evaluation.

\subsubsection{A formula for the inverse Poincar\'e duality map}\label{subsec:inverse-pd}

\pid{GB3-404}
We also write $c_A$ and $c_K$ for the corresponding integral cellular chains. Setting $t=1$ in \eqref{eq:zero-surgery-boundaries} gives $\partial_3c_A=\partial_3c_K\ne0$.
For the filling along the knot, the boundary map of the pair sends the relative class of $c_K$ to the fundamental class of the standard torus \cite[Proposition~3.6]{YanagidaIAR26}.
The parametrization has degree $-1$ with respect to the boundary orientation of the exterior \cite[Proposition~5.5]{YanagidaIAR26}, so it preserves the boundary orientation of the attached solid torus.
Thus $c_K$ has coefficient $+1$ with the orientation of Section~\ref{subsec:twisted-homology}, and the fundamental class is
\begin{equation}\label{eq:oriented-fundamental-cycle}
[X_K]=[-c_A+c_K]\in H_3(X_K;\mathbb Z).
\end{equation}

\pid{GB3-010}
Write a $2$-chain as $(\mathbf c,b)^T\in\Lambda^n\oplus\Lambda$, where $b$ is the coefficient of the longitude cell $f_{n+1}$. Its boundary is $P_\gamma(\mathbf c+\mathbf k b)$ by \eqref{eq:zero-surgery-boundaries}.
For $\mathbf x\in\Lambda^{n-1}$, the row $(E\mathbf x)^*S$ from \eqref{eq:goldschmidt-matrix} defines the $2$-cochain
\begin{equation}\label{eq:explicit-cocycle}
\xi_{\mathbf x}(\mathbf c,b)=(1-t^{-1})(E\mathbf x)^*S(\mathbf c+\mathbf k b).
\end{equation}

\begin{lemma}[A formula for the inverse Poincar\'e duality map]\label{lem:chain-evaluation}
\pid{GB3-011}
If $K$ is a nontrivial knot, then each $\xi_{\mathbf x}$ is a cocycle and
$[-\xi_{\mathbf x}]=\operatorname{PD}^{-1}[E\mathbf x]$.
\end{lemma}

\begin{proof}
\pid{GB3-212}
Both columns $(\mathbf c,b)^T$ of $\partial_3$ in \eqref{eq:zero-surgery-boundaries} satisfy $\mathbf c+\mathbf k b=\mathbf v$, since $\mathbf q-(1-t^{-1})\mathbf k=\mathbf v$.
The row formula for $E^*S$ gives $E^*S\mathbf v=0$, so $\xi_{\mathbf x}$ is a cocycle.
By \eqref{eq:conjugate-cochains}, $\mathbf x\mapsto\xi_{\mathbf x}$ is $\Lambda$-linear, so it suffices to compute the cap product on a basis.

\pid{GB3-407}
For $1\le j<n$, let $\xi_j$ be $\xi_{\mathbf x}$ with $\mathbf x$ the $j$th standard basis vector of $\Lambda^{n-1}$. Applying row $j$ of $E^*S$ in \eqref{eq:explicit-cocycle} and using $t v_j=v_{j+1}$ gives
\begin{equation}\label{eq:basis-cocycle-evaluation}
\xi_j(\mathbf c,b)=(t-1)c_j+(t^{-1}-1)c_{j+1}+(tq_j-q_{j+1})b.
\end{equation}

\pid{GB3-013}
We take all congruences below in $\Lambda^n/\operatorname{im}\partial_2=\Lambda^n/\operatorname{im}P_\gamma$. By \eqref{eq:oriented-fundamental-cycle}, it suffices to show that $\xi_j\frown(c_A-c_K)\equiv\mathbf e_j-\mathbf e_{j+1}$.
For a word $v\in F$, write $\boldsymbol\alpha(v)=(\varepsilon_K(\partial v/\partial x_i))_{i=1}^n$ for its column of Fox derivatives after applying $\varepsilon_K$.
If two words represent the same element of $\pi$, their Fox derivative columns differ by a linear combination of the boundary columns of the relators.
Since $K$ is nontrivial, $X_K$ is a $K(\pi,1)$ \cite[Section~3.3]{MP}.
By the comparison theorem for free resolutions, Trotter's diagonal approximation is chain homotopic to the geometric one. We may therefore use it to compute the cap product with the cycle $c_A-c_K$ \cite[Section~2.4]{Tro62}, \cite[Theorem~3.15]{MP}.
If the boundary of $c$ in the crossed complex is $\partial_3 c=\prod_\ell(v_\ell\cdot\rho_{p_\ell}^{\eta_\ell})$, with $\eta_\ell=\pm1$, then
\begin{equation}\label{eq:trotter-diagonal}
\xi_j\frown c\equiv
\sum_\ell\eta_\ell\,\overline{\varepsilon_K(v_\ell)\xi_j(f_{p_\ell})}\,\boldsymbol\alpha(v_\ell)
\pmod{\operatorname{im}\partial_2}.
\end{equation}
Indeed, the terms in Trotter's $(2,1)$ component whose right factor is the boundary of a $2$-cell give boundaries under \eqref{eq:cap-product}.
Evaluating the left factor $v_\ell f_{p_\ell}$ in the remaining terms gives the formula.

\pid{GB3-022}
For the braid axis, set $u_i=\gamma(x_1\cdots x_{i-1})$ in \eqref{eq:crossed-boundary-axis}. Then $\varepsilon_K(u_i)=t^{i-1}$.
By \eqref{eq:basis-cocycle-evaluation}, only the terms with $i=j,j+1$ contribute. The product rule for Fox derivatives gives
\[
\xi_j\frown c_A
\equiv (1-t)t^{-j}\bigl(\boldsymbol\alpha(u_j)-\boldsymbol\alpha(u_{j+1})\bigr)
=(1-t^{-1})\boldsymbol\alpha(\gamma(x_j))
\equiv(1-t^{-1})\mathbf e_j.
\]
The last congruence uses the relation $\gamma(x_j)=x_j$ in $\pi$.

\pid{GB3-023}
For the filling along the knot, we use the relation $z_i x_i=x_1z_i$ in $\pi$.
It holds for $i_1=1$ since $z_1\in\langle x_1\rangle$. The identity $w_ix_{\tau(i)}=x_iw_i$ and~\eqref{eq:longitude-word} then show by induction that $z_i x_i=x_1z_i$ for $i=i_2,\ldots,i_n$.
Taking Fox derivatives gives $\boldsymbol\alpha(z_i)+q_i\mathbf e_i\equiv\mathbf e_1+t\boldsymbol\alpha(z_i)$. Since $\bar q_i=q_i^{-1}$, it follows that
\begin{equation}\label{eq:longitude-fox-congruence}
(1-t)\bar q_i\boldsymbol\alpha(z_i)\equiv\bar q_i\mathbf e_1-\mathbf e_i.
\end{equation}

\pid{GB3-406}
In the first factor of \eqref{eq:crossed-boundary-knot}, we have $\boldsymbol\alpha(1)=0$. For the last factor, $\boldsymbol\alpha(\lambda)=\partial_2 f_{n+1}$ gives
$t\boldsymbol\alpha(x_1^{-1}\lambda)=-\mathbf e_1+\boldsymbol\alpha(\lambda)\equiv-\mathbf e_1$.
Of the remaining factors, only those involving $\rho_j$ and $\rho_{j+1}$ can contribute. Using \eqref{eq:trotter-diagonal}, \eqref{eq:longitude-fox-congruence}, and $\xi_j(f_{n+1})=tq_j-q_{j+1}$ from \eqref{eq:basis-cocycle-evaluation}, we obtain
\begin{align*}
\xi_j\frown c_K
&\equiv t^{-1}(\bar q_j\mathbf e_1-\mathbf e_j)
       -(\bar q_{j+1}\mathbf e_1-\mathbf e_{j+1})
       -\overline{tq_j-q_{j+1}}\,\mathbf e_1\\
&=-t^{-1}\mathbf e_j+\mathbf e_{j+1}.
\end{align*}

\pid{GB3-024}
Thus $\xi_j\frown(c_A-c_K)\equiv\mathbf e_j-\mathbf e_{j+1}$, and $\Lambda$-linearity gives $\xi_{\mathbf x}\frown(c_A-c_K)\equiv E\mathbf x$.
The formula \eqref{eq:oriented-fundamental-cycle} for the fundamental class now gives $[-\xi_{\mathbf x}]\frown[X_K]=[E\mathbf x]$.
\end{proof}

\subsubsection{Evaluation of the Blanchfield pairing}\label{subsec:pairing-evaluation}

\begin{proof}[Proof of Theorem~\ref{thm:comparison}]
\pid{GB3-014}
First suppose that $K$ is nontrivial.
By \eqref{eq:rational-acyclic}, there is a $1$-cochain $\beta$ with coefficients in $\mathbb Q(t)$ such that $\partial^*\beta=-\xi_{\mathbf x}$.
By Lemma~\ref{lem:chain-evaluation} and the definition of the Bockstein homomorphism, $\beta\bmod\Lambda$ represents $\operatorname{BS}^{-1}\operatorname{PD}^{-1}[E\mathbf x]$.
The $2$-chain $\mathbf w=(LW_\gamma^{-1}\mathbf y,0)^T$ with coefficients in $\mathbb Q(t)$ has boundary $P_\gamma LW_\gamma^{-1}\mathbf y=E\mathbf y$.
Extend $\beta$ and $\xi_{\mathbf x}$ linearly to chains with coefficients in $\mathbb Q(t)$. Then \eqref{eq:blanchfield-homological} and \eqref{eq:explicit-cocycle} give
\begin{align*}
\operatorname{Bl}_K([E\mathbf x],[E\mathbf y])
 &=\beta(\partial_2\mathbf w)+\Lambda=-\xi_{\mathbf x}(\mathbf w)+\Lambda\\
 &=-(1-t^{-1})(E\mathbf x)^*SLW_\gamma^{-1}\mathbf y+\Lambda\\
 &=-(1-t^{-1})\operatorname{Go}_\gamma([\mathbf x],[\mathbf y]).
\end{align*}
If $K$ is the unknot, both modules in \eqref{eq:alexander-iso} are zero, so the theorem also holds in this case.
\end{proof}

\subsection{The comparison theorem and the inverse Poincar\'e duality map}\label{subsec:comparison-discussion}
\pid{GB3-500}
The change of coordinates $(\mathbf c,b)\mapsto(\mathbf c+\mathbf k b,b)$ depends on the braid through $\mathbf k$.
In these coordinates, the cocycle $-\xi_{\mathbf x}$ representing $\operatorname{PD}^{-1}[E\mathbf x]$ uses only $\mathbf x$ and the matrices $E,S$, which depend only on the number of strands. The bounding chain $(LW_\gamma^{-1}\mathbf y,0)^T$ has $b=0$, so the change of coordinates fixes it.

\pid{GB3-501}
Goldschmidt's construction already combines a matrix determined by the number of strands with the inverse of a presentation matrix \cite[p.~286]{G}.
Friedl and Powell use the intersection form of a surface to construct a cochain representing inverse Poincar\'e duality. For a mapping torus they take the coefficient system given by projection to the base circle \cite[Lemma~3.2 and Corollary~1.2]{FP}.
Our coefficient system sends the positive meridian of each hole to $t$ and a loop around the base circle to $1$.
Lemma~\ref{lem:chain-evaluation} shows that, with these coefficients, the evaluation coming from the Squier form on the punctured disk gives the inverse Poincar\'e duality map for $X_K$ after filling the braid axis and performing 0-surgery on the knot.

\Needspace{8\baselineskip}

\section{The local Blanchfield pairing and signature jumps}\label{sec:local}

\pid{GB4-001}
Our aim is to compute how the Levine--Tristram signature changes as one crosses a root of the Alexander polynomial on the unit circle.
We first relate the jump to the residue form of the local Blanchfield pairing.
Under the hypotheses of Theorem~\ref{thm:regular-points}(3), the comparison theorem then gives a formula for the half-jump in terms of the angular derivative of the reduced Burau matrix.

\subsection{The signature formula and the jump}\label{subsec:signatures}

\pid{GB2-010}
Let $\sigma_K(\omega)$ denote the Levine--Tristram signature. At a root of the Alexander polynomial, we use the unaveraged value. With our sign convention, the classical signature $\sigma_K(-1)$ of a positive torus knot is negative~\cite{Lev69,Tri}.
The pairing $-\operatorname{Bl}_K$ admits a Hermitian presentation matrix $A$ over $\Lambda$~\cite[Proposition~2.1]{BF}. Thus, under the isomorphism $\operatorname{coker}A\cong H_1(X_K;\Lambda)$, we have
\( -\operatorname{Bl}_K([\mathbf x],[\mathbf y])=\mathbf x^*A^{-1}\mathbf y+\Lambda \).
In this presentation, the formula of Borodzik and Friedl~\cite[Lemma~3.2]{BF} gives
\begin{equation}\label{eq:bf-signature}
\sigma_K(\omega)=\operatorname{sign}A(\omega)-\operatorname{sign}A(1)
\qquad(\omega\in S^1).
\end{equation}
The minus sign in $-\operatorname{Bl}_K$ comes from the formula of Friedl and Powell~\cite[Proposition~1.5]{FP} with our conventions. Interchanging the variables to make the first one conjugate-linear preserves this sign.

\pid{GB4-201}
Here $\det A$ agrees with $\Delta_K$ up to a unit. By~\eqref{eq:bf-signature}, $\sigma_K$ is locally constant and even-valued away from the roots. It is invariant under complex conjugation and satisfies $\sigma_K(1)=0$.
At each point we define the one-sided limits, the averaged signature, and the half-jump by
\begin{align*}
\sigma_K^\pm(\omega)&=\lim_{s\downarrow0}\sigma_K(\omega e^{\pm is}),&
\sigma_K^{\mathrm{av}}(\omega)&=\frac{\sigma_K^+(\omega)+\sigma_K^-(\omega)}2,\\
j_K(\omega)&=\frac{\sigma_K^+(\omega)-\sigma_K^-(\omega)}2.
\end{align*}
The function $j_K$ is Livingston's jump function~\cite{L20}. At a root, the value of $\sigma_K$ can differ from the average of its one-sided limits.
Complex conjugation interchanges the one-sided limits, so $j_K(\bar\omega)=-j_K(\omega)$ and $\sigma_K^{\mathrm{av}}(\bar\omega)=\sigma_K^{\mathrm{av}}(\omega)$.

\subsection{The residue form and the signature jump}\label{subsec:local-coefficients}

Fix $\omega\in S^1$ and write $t=\omega e^{is}$, so that $s$ increases with the angle. Let $\mathcal O=\mathbb C\{s\}$ be the discrete valuation ring of convergent power series. Its involution conjugates the coefficients and fixes $s$.
This substitution defines an embedding $\Lambda\hookrightarrow\mathcal O$ that preserves the involution~\cite[Section~3.3]{BCP-I}.
Since $\mathcal O$ is torsion-free over the principal ideal domain $\mathbb C[t^{\pm1}]$, and $\mathbb C[t^{\pm1}]$ is flat over $\Lambda$, we have $H_1(X_K;\mathcal O)\cong\mathcal O\otimes_\Lambda H_1(X_K;\Lambda)$.

\pid{GB4-203}
Extending scalars in $\operatorname{Bl}_K$ gives the \emph{local Blanchfield pairing}~\cite[Section~3.3, Proposition~3.4]{BCP-I}
\[
\operatorname{Bl}_{K,\omega}:H_1(X_K;\mathcal O)\times H_1(X_K;\mathcal O)
\longrightarrow\operatorname{Frac}(\mathcal O)/\mathcal O.
\]
The matrix $A(\omega e^{is})^{-1}$ represents $-\operatorname{Bl}_{K,\omega}$.
If $sH_1(X_K;\mathcal O)=0$, the local pairing takes values in $s^{-1}\mathcal O/\mathcal O$. Let $\operatorname{res}_s$ take the coefficient of $s^{-1}$. The \emph{residue form} of the local Blanchfield pairing is given by
\begin{equation}\label{eq:residue-form}
\operatorname{Res}_{K,\omega}(x,y)=\operatorname{res}_s\operatorname{Bl}_{K,\omega}(x,y)
\qquad(x,y\in H_1(X_K;\mathcal O)).
\end{equation}
This is the scalar form of Farber and Levine. It is a nondegenerate Hermitian form~\cite[Section~2.3]{FaL}.
The following is the local formula for the jump in this case, written with our sign convention~\cite[Theorem~2.3]{Lev}, \cite[Proposition~5.11]{BCP-I}.

\begin{proposition}[The residue form and the signature jump]\label{prop:residue-signature}
\pid{GB4-049}
Let $K$ be a knot and let $\omega\in S^1\setminus\{1\}$. Suppose that $sH_1(X_K;\mathcal O)=0$.
Then
\begin{equation}\label{eq:jump-residue}
\sigma_K^\pm(\omega)=\sigma_K(\omega)\mp\operatorname{sign}\operatorname{Res}_{K,\omega}.
\end{equation}
In particular, $j_K(\omega)=-\operatorname{sign}\operatorname{Res}_{K,\omega}$ and
$\sigma_K^{\mathrm{av}}(\omega)=\sigma_K(\omega)$.
\end{proposition}

\begin{proof}
\pid{GB4-301}
Near $\omega$, diagonalize the Hermitian presentation matrix $A(t)$ of $-\operatorname{Bl}_K$ by an analytic congruence~\cite[Lemma~3.14]{BCP-I} and put $t=\omega e^{is}$.
This change of basis induces an isometry of the local pairings on the cokernels. Since $sH_1(X_K;\mathcal O)=0$, each diagonal entry that vanishes at the origin has the form $s u_i(s)$ with $u_i(0)\in\mathbb R^\times$.
This entry contributes zero to the signature at the origin and $\pm\operatorname{sgn}u_i(0)$ at $\pm s$ for all sufficiently small $s>0$.
The corresponding entry of the residue form is $-1/u_i(0)$, since $A^{-1}$ represents $-\operatorname{Bl}_{K,\omega}$. The unit entries keep their signs and give no local cokernel. Summing in~\eqref{eq:bf-signature} gives~\eqref{eq:jump-residue}.

\end{proof}

\subsection{The local pairing in terms of the reduced Burau matrix}\label{subsec:reduced-presentation}

\pid{GB4-007}
Let $n\ge2$ and $\gamma\in B_n$. The matrix $U_\gamma$ preserves $\ker\mathbf1^T=\operatorname{im}E$. Its restriction, in the basis given by the columns of $E$, is the reduced Burau matrix $M_\gamma$~\cite[Section~2]{G}. Thus $U_\gamma E=EM_\gamma$, and~\eqref{eq:burau-product} gives $M_{\gamma\zeta}=M_\gamma M_\zeta$.

\pid{GB4-205}
To compute the pairing in this basis, we restrict the form defined by $(1-t^{-1})S$ to $\operatorname{im}E$. Its matrix is
\[
\Omega=(1-t^{-1})E^*SE
=(1-t^{-1})
\begin{pmatrix}
1+t&-1&&0\\
-t&1+t&\ddots&\\
&\ddots&\ddots&-1\\
0&&-t&1+t
\end{pmatrix}
\in\operatorname{Mat}_{n-1}(\Lambda).
\]
This matrix depends only on the number of strands $n$ and is independent of $\gamma$.
Up to a change of variable and multiplication by a scalar, it gives the Squier form (Section~\ref{subsec:goldschmidt}).

\pid{GB4-401}
The matrix $\Omega$ satisfies
\begin{equation}\label{eq:F-properties}
\begin{gathered}
\Omega^*=-\Omega,\qquad M_\gamma^*\Omega M_\gamma=\Omega,\\
\det\Omega=(1-t^{-1})^{n-1}(1+t+\cdots+t^{n-1}).
\end{gathered}
\end{equation}
The first two identities follow from $S^*=t^{-1}S$ and $U_\gamma^*SU_\gamma=S$.
A single change of basis gives both the determinant formula and the presentation of the local pairing. Since the columns of $[L,\mathbf v]$ form a basis of $\Lambda^n$, there is a unique matrix $C$ such that $E\equiv LC\pmod{\Lambda\mathbf v}$ column by column.
The identities $P_\gamma\mathbf v=E^*S\mathbf v=0$ and $P_\gamma L=EW_\gamma$ give
\begin{equation}\label{eq:reduced-factorization}
 I-M_\gamma=W_\gamma C,\qquad E^*SE=E^*SL\,C .
\end{equation}
Since $[L,\mathbf v]^{-1}[E,\mathbf v]$ is block triangular with diagonal blocks $C$ and $1$, we have $\det C=\det[E,\mathbf v]/\det[L,\mathbf v]=(1+t+\cdots+t^{n-1})/t^{n-1}$. To evaluate the numerator, replace the last row of $[E,\mathbf v]$ by the sum of its rows.
Since $\det(E^*SL)=t^{n-1}$, we obtain the formula for $\det\Omega$ in~\eqref{eq:F-properties} and the identity
\begin{equation}\label{eq:burau-alexander-determinant}
t^{n-1}\det(I-M_\gamma)=(1+t+\cdots+t^{n-1})\det W_\gamma.
\end{equation}
When the closure is a knot, $\det W_\gamma$ agrees with $\Delta_K$ up to a unit.

\Needspace{12\baselineskip}
\begin{lemma}[The local pairing in Burau coordinates]\label{lem:local-coordinates}
\pid{GB4-004}
Let $n\ge2$, and let $\gamma\in B_n$ be a braid whose closure $K$ is a knot.
If $\omega\in S^1$ satisfies $1+\omega+\cdots+\omega^{n-1}\ne0$, then $[\mathbf x]\mapsto[E\mathbf x]$ induces an isomorphism
\[
\operatorname{coker}_{\mathcal O}\bigl(I-M_\gamma(\omega e^{is})\bigr)
\xrightarrow{\ \cong\ }H_1(X_K;\mathcal O).
\]
For $\mathbf x,\mathbf y\in\mathcal O^{n-1}$, the following identity holds in $\operatorname{Frac}(\mathcal O)/\mathcal O$.
\begin{equation}\label{eq:reduced-linking-values}
-\operatorname{Bl}_{K,\omega}([E\mathbf x],[E\mathbf y])
=\mathbf x^*\Omega(\omega e^{is})\bigl(I-M_\gamma(\omega e^{is})\bigr)^{-1}\mathbf y+\mathcal O.
\end{equation}
We take the inverse over the fraction field of $\mathcal O$.
\end{lemma}

\begin{proof}
\pid{GB4-005}
Put $t=\omega e^{is}$. The hypothesis implies that $C$ is invertible over $\mathcal O$, so $I-M_\gamma$ and $W_\gamma$ have the same image by~\eqref{eq:reduced-factorization}. Extending scalars in~\eqref{eq:alexander-iso} therefore gives the required isomorphism.
The same two identities give $\Omega(I-M_\gamma)^{-1}=(1-t^{-1})E^*SL W_\gamma^{-1}$ over the fraction field. Now~\eqref{eq:goldschmidt-matrix} and the comparison theorem give~\eqref{eq:reduced-linking-values}.

\end{proof}

\pid{GB4-008}
By~\eqref{eq:F-properties}, $\Omega(\omega)$ is invertible precisely when $\omega^n\ne1$. The lemma also applies at $\omega=1$, where the local module vanishes since $\Delta_K(1)=\pm1$.

\subsection{A jump formula from the first derivative of the reduced Burau matrix}\label{subsec:first-derivative}

\pid{GB4-024}
Write $\dot M_\gamma(\omega)=\left.\frac{d}{ds}M_\gamma(\omega e^{is})\right|_{s=0}=i\omega\frac{dM_\gamma}{dt}(\omega)$ for the angular derivative.

\begin{theorem}[A first-derivative formula for the jump, Theorem~\ref{thm:intro-B}]\label{thm:regular-points}
\pid{GB4-025}
Let $n\ge2$, and let $\gamma\in B_n$ be a braid whose closure $K$ is a knot.
Suppose that $\omega\in S^1$ satisfies $\omega^n\ne1$. Set $V_\omega=\ker\bigl(I-M_\gamma(\omega)\bigr)\subset\mathbb C^{n-1}$.

\begin{enumerate}
\item[(1)] For $\mathbf x,\mathbf y\in V_\omega$, the formula
\[
\Gamma_\omega(\mathbf x,\mathbf y)
=\mathbf x^*\Omega(\omega)\dot M_\gamma(\omega)\mathbf y
\]
defines a Hermitian form $\Gamma_\omega$ on $V_\omega$.
\item[(2)] The following three conditions are equivalent.
\textup{(a)} The form $\Gamma_\omega$ is nondegenerate.
\textup{(b)} We have $sH_1(X_K;\mathcal O)=0$.
\textup{(c)} The dimension of $V_\omega$ equals $\operatorname{ord}_\omega\Delta_K$, the order of vanishing of $\Delta_K$ at $\omega$.
In particular, all three conditions hold when $\omega$ is a simple root of $\Delta_K$.
\item[(3)] Under the conditions in~(2), the map
\[
V_\omega\longrightarrow H_1(X_K;\mathcal O),
\qquad
\mathbf z\longmapsto[E\dot M_\gamma(\omega)\mathbf z]
\]
is a complex-linear isomorphism. It pulls the residue form $\operatorname{Res}_{K,\omega}$ back to $-\Gamma_\omega$.
In particular,
\[
\begin{gathered}
\sigma_K^\pm(\omega)=\sigma_K(\omega)\pm\operatorname{sign}\Gamma_\omega,
\\
j_K(\omega)=\operatorname{sign}\Gamma_\omega,
\qquad
\sigma_K^{\mathrm{av}}(\omega)=\sigma_K(\omega).
\end{gathered}
\]
\item[(4)] If $M_\gamma(\omega)=I$, then $V_\omega=\mathbb C^{n-1}$ and the matrix of $\Gamma_\omega$ in the standard basis is $\Omega(\omega)\dot M_\gamma(\omega)$. In this case, the conditions in~(2) are equivalent to $\det\dot M_\gamma(\omega)\ne0$.
\end{enumerate}
\end{theorem}

\begin{proof}
\pid{GB4-403}
We first prove~(1).
Substitute $t=\omega e^{is}$ in the identity $M_\gamma^*\Omega M_\gamma=\Omega$ for real $s$ and differentiate at $s=0$.
Since $M_\gamma(\omega)$ fixes $\mathbf x,\mathbf y\in V_\omega$, the terms involving the derivative of $\Omega$ cancel when we evaluate the identity on these vectors. This gives
\begin{equation}\label{eq:first-derivative-skew}
\mathbf x^*\bigl(\dot M_\gamma(\omega)^*\Omega(\omega)
+\Omega(\omega)\dot M_\gamma(\omega)\bigr)\mathbf y=0
\qquad(\mathbf x,\mathbf y\in V_\omega).
\end{equation}
Together with $\Omega(\omega)^*=-\Omega(\omega)$, this shows that $\Gamma_\omega$ is Hermitian.

\pid{GB4-026}
For the rest of the proof, write $M(s)=M_\gamma(\omega e^{is})$. Since $M(0)^*\Omega(\omega)M(0)=\Omega(\omega)$ and $\Omega(\omega)$ is invertible, we have $\ker\bigl((I-M(0))^*\bigr)=\Omega(\omega)V_\omega$.
Thus $(\mathbf x,[\mathbf z])\mapsto\mathbf x^*\Omega(\omega)\mathbf z$ defines a nondegenerate pairing between $V_\omega$ and $\operatorname{coker}_{\mathbb C}(I-M(0))$. Consider the map
\[
 d:V_\omega\longrightarrow\operatorname{coker}_{\mathbb C}(I-M(0)),\qquad
 \mathbf y\longmapsto[M'(0)\mathbf y]=[\dot M_\gamma(\omega)\mathbf y].
\]
Composing the pairing with $d$ in the second variable gives $\Gamma_\omega$. It follows that (a) holds if and only if $d$ is an isomorphism.

\pid{GB4-513}
We use the Smith normal form of $I-M(s)$ to compare the three conditions. Since $\omega^n\ne1$, the factor $1+t+\cdots+t^{n-1}$ in~\eqref{eq:burau-alexander-determinant} is a unit in $\mathcal O$. The substitution $t=\omega e^{is}$ is a local change of coordinates, so $\det(I-M(s))$ is not identically zero and its order of vanishing is $\operatorname{ord}_\omega\Delta_K$.
Write the nonunit diagonal entries as $s^{a_1},\ldots,s^{a_r}$, where $a_i\ge1$. Lemma~\ref{lem:local-coordinates} gives
\[
 H_1(X_K;\mathcal O)\cong\bigoplus_{i=1}^r\mathcal O/(s^{a_i}),\qquad
 \dim V_\omega=r,\qquad \operatorname{ord}_\omega\Delta_K=\sum_{i=1}^r a_i .
\]
Thus (b) and (c) each hold if and only if every $a_i$ equals $1$.

We now compute $d$ in the bases that give the Smith normal form. Let $T_1(s)$ and $T_2(s)$ denote the corresponding row and column transformations. When we differentiate $T_1(I-M)T_2$ at the origin, $T_1'(I-M)T_2$ vanishes on the kernel and $T_1(I-M)T_2'$ vanishes after projection to the cokernel.
Since $d$ is induced by $M'(0)=-(I-M)'(0)$, its matrix in these bases is diagonal with $i$th entry $-\left.\frac{d}{ds}s^{a_i}\right|_{s=0}$. This entry is $-1$ if $a_i=1$ and $0$ if $a_i\ge2$. Thus $d$ is an isomorphism if and only if every $a_i$ equals $1$, proving~(2). At a simple root, $\sum_i a_i=1$, so all three conditions hold.

\pid{GB4-208}
Now assume the conditions in~(2).
Since $s\operatorname{coker}_{\mathcal O}(I-M(s))=0$, evaluation at $s=0$ gives $\operatorname{coker}_{\mathcal O}(I-M(s))\cong\operatorname{coker}_{\mathbb C}(I-M(0))$. Together with $d$ and Lemma~\ref{lem:local-coordinates}, this gives the isomorphism in~(3).
For $\mathbf y\in V_\omega$, we have $M(0)\mathbf y=\mathbf y$, so $(M(s)-I)\mathbf y/s$ is analytic with constant term $\dot M_\gamma(\omega)\mathbf y$. It represents the same class as its constant term because $s$ annihilates the cokernel.
Substitute this representative in the second variable of~\eqref{eq:reduced-linking-values}. Since $(I-M(s))^{-1}(M(s)-I)\mathbf y/s=-\mathbf y/s$, we obtain, for $\mathbf x,\mathbf y\in V_\omega$,
\begin{equation}\label{eq:residue-congruence}
\begin{aligned}
&\operatorname{Res}_{K,\omega}([E\dot M_\gamma(\omega)\mathbf x],[E\dot M_\gamma(\omega)\mathbf y])\\
&\quad=\operatorname{res}_s\bigl(s^{-1}\mathbf x^*\dot M_\gamma(\omega)^*\Omega(\omega e^{is})\mathbf y\bigr)\\
&\quad=\mathbf x^*\dot M_\gamma(\omega)^*\Omega(\omega)\mathbf y
=-\Gamma_\omega(\mathbf x,\mathbf y).
\end{aligned}
\end{equation}
The last equality follows from~\eqref{eq:first-derivative-skew}.

\pid{GB4-209}
Proposition~\ref{prop:residue-signature} now gives the signature formula. When $M_\gamma(\omega)=I$, part~(4) follows from~(2) and~(3) since $V_\omega=\mathbb C^{n-1}$ and $\Omega(\omega)$ is invertible.
\end{proof}

\subsection{Scope of the formula and a bound on the jump}\label{subsec:jump-formula-scope}

\pid{GB4-510}
The condition $sH_1(X_K;\mathcal O)=0$ depends only on the knot and the point $\omega$. If $\omega\ne1$ satisfies $\omega^n=1$, a single stabilization $\gamma\sigma_n\in B_{n+1}$ preserves the closure $K$ and gives $\omega^{n+1}=\omega\ne1$. If $s$ annihilates the local module, Theorem~\ref{thm:regular-points} applies to the stabilized braid.
At roots where $sH_1(X_K;\mathcal O)\ne0$, computing the jump generally requires higher-order terms~\cite[Sections~3.12--3.13]{FaL}.

\pid{GB4-514}
For a knot that is the closure of an $n$-braid, the absolute value of the half-jump is at most $n-1$.
An eigenvalue of the presentation matrix $A(t)$ in~\eqref{eq:bf-signature} can change sign near $\omega$ only if it vanishes at $\omega$.
The dimension of the kernel of $A(\omega)$ equals that of $H_1(X_K;\mathcal O)/sH_1(X_K;\mathcal O)$. Since the presentation in~\eqref{eq:integral-presentation} has $n-1$ generators, we obtain
\[
|j_K(\omega)|
\le\dim_{\mathbb C}\bigl(H_1(X_K;\mathcal O)/sH_1(X_K;\mathcal O)\bigr)
\le n-1.
\]
If $\omega^n\ne1$, then Lemma~\ref{lem:local-coordinates} identifies the middle term with $\dim V_\omega$. Thus $|j_K(\omega)|=n-1$ can hold only when $M_\gamma(\omega)=I$.
The family in Section~\ref{sec:family} attains this bound.

\section{The topological 4-genus of positive 3-braid knots}\label{sec:family}

\pid{GB2-016}
We exhibit a family of positive 3-braid knots whose topological 4-genus exceeds the lower bound from the maximum signature by one.
Here $g_4^{\mathrm{top}}(K)$ is the least genus among compact, connected, oriented surfaces properly embedded in $B^4$ that are locally flat and have oriented boundary $K$.
As in the introduction, the maximum in the definition of $\widehat\sigma(K)$ is taken away from the roots of $\Delta_K$~\cite[Equation~(5) and Remark~4.7]{BLMT}.
These invariants satisfy $\widehat\sigma(K)/2\le g_4^{\mathrm{top}}(K)$~\cite{P}.

\pid{GB5-019}
Let $a=\sigma_1$ and $b=\sigma_2$ be the standard generators of $B_3$, and let $c=(ab)^3$ generate its center.
For each integer $h\ge1$, set
\begin{equation}\label{eq:family-positive}
 \gamma_h=c^{6h}a^{-9}b^9=(ba^2b)^{6h}a^{12h-9}b^9,\qquad K_h=\widehat{\gamma_h}.
\end{equation}
The two words represent the same braid because $c=(ba)^3=ba(bab)a=ba^2ba^2$ and $c$ is central.
The word on the right is positive and has exponent sum $36h$.
The permutation induced by $c$ is the identity, and $a^{-9}b^9$ induces a $3$-cycle, so $K_h$ is a knot.

\begin{theorem}[A family with a gap of one in the signature bound, Theorem~\ref{thm:intro-C}]\label{thm:application}
\pid{GB5-020}
For each integer $h\ge1$, $K_h$ is a knot given by the closure of a positive 3-braid.
These knots are pairwise distinct and satisfy
\[
\widehat\sigma(K_h)=24h,\qquad
g_4^{\mathrm{top}}(K_h)=12h+1.
\]
In particular, $g_4^{\mathrm{top}}(K_h)-\widehat\sigma(K_h)/2=1$.
\end{theorem}

\pid{GB5-021}
In Section~\ref{subsec:family-signatures} we use Theorem~\ref{thm:regular-points} to compute the half-jumps at selected roots of the Alexander polynomial.
The locations of the roots and a bound of Gambaudo and Ghys then determine the maximum signature.
In Section~\ref{subsec:family-genus} we apply Livingston's bound using the half-jump at one root of a cyclotomic polynomial and the averaged signature at another root of the same polynomial.
This lower bound and an upper bound obtained by twisting determine the genus.

\subsection{Signature jumps and the maximum signature}\label{subsec:family-signatures}

\subsubsection{The Alexander polynomial and its roots}\label{subsec:family-roots}

\pid{GB5-006}
The reduced Burau matrix of $\gamma_h$ gives both the Alexander polynomial of $K_h$ and the local form.
In the basis of Section~\ref{subsec:alexander}, the generators have matrices
\begin{equation}\label{eq:three-braid-matrices}
 M_a(t)=\begin{pmatrix}-t&1\\0&1\end{pmatrix},\qquad
 M_b(t)=\begin{pmatrix}1&0\\t&-t\end{pmatrix}.
\end{equation}
Since $M_c=(M_a M_b)^3=t^3I_2$, we have
\begin{equation}\label{eq:family-burau}
 M_h(t):=M_{\gamma_h}(t)=t^{18h}M_a(t)^{-9}M_b(t)^9.
\end{equation}

\pid{GB5-007}
For $t\ne0,-1$ and $u=a,b$, set $\Pi_u=(I_2-M_u)/(1+t)$.
Equation~\eqref{eq:three-braid-matrices} gives $\Pi_u^2=\Pi_u$, and hence
\begin{equation}\label{eq:generator-powers}
 M_u^k=I_2+\bigl((-t)^k-1\bigr)\Pi_u
\end{equation}
for every integer $k$.

\pid{GB5-023}
The genus bound uses two primitive $18$th roots of unity,
\begin{equation}\label{eq:chosen-roots}
 \omega_1=e^{\pi i/9},\qquad \omega_2=e^{7\pi i/9}.
\end{equation}
To determine the signature at $\omega_2$ from its value at $-1$, we locate the roots of the Alexander polynomial on the upper arc from $e^{2\pi i/3}$ to $-1$.

\begin{lemma}[The Alexander polynomial and its roots on a closed arc]\label{lem:indefinite-roots}
\pid{GB5-028}
Let $\Phi_d$ denote the $d$th cyclotomic polynomial, and define the polynomials
\[
 f(t)=\sum_{j=0}^8(-t)^j=\Phi_6(t)\Phi_{18}(t),\qquad
 g_h(t)=\frac{t^{18h}-1}{1+t+t^2}.
\]
Normalize $\Delta_{K_h}$ to be symmetric with $\Delta_{K_h}(1)=1$.
Then for $\omega=e^{i\theta}$,
\begin{equation}\label{eq:family-alexander-explicit}
 \Delta_{K_h}(\omega)=|f(\omega)|^2-(1+2\cos\theta)|g_h(\omega)|^2.
\end{equation}
Both $\omega_1$ and $\omega_2$ are roots of $\Delta_{K_h}$, and $\omega_2$ is its only root on the closed arc $2\pi/3\le\theta\le\pi$.
\end{lemma}

\begin{proof}
\pid{GB5-205}
Write $N=M_a^{-9}M_b^9$ and $q=t^{18h}$.
Since $\det M_a=\det M_b=-t$, we have $\det N=1$. Thus
\[
 \det(I_2-qN)=(q-1)^2+q\det(I_2-N),\qquad
 \det(I_2-N)=\frac{\det(M_a^9-M_b^9)}{\det(M_a^9)} .
\]
Equation~\eqref{eq:generator-powers} gives $M_a^9-M_b^9=f(t)(M_a-M_b)$, and \eqref{eq:three-braid-matrices} gives $\det(M_a-M_b)=-(1+t+t^2)$.
It follows that
\[
 \frac{\det(I_2-M_h)}{1+t+t^2}
 =(1+t+t^2)\,g_h(t)^2+t^{18h-9}f(t)^2 .
\]
\pid{GB5-206}
By \eqref{eq:burau-alexander-determinant} and the presentation in Section~\ref{subsec:alexander}, the left-hand side equals $\Delta_{K_h}$ up to a unit.
Since $f(t^{-1})=t^{-8}f(t)$ and $g_h(t^{-1})=-t^{2-18h}g_h(t)$, multiplying the right-hand side by $t^{1-18h}$ gives a symmetric Laurent polynomial with value $1$ at $t=1$.
Substituting $t=e^{i\theta}$ gives \eqref{eq:family-alexander-explicit}.

\pid{GB5-029}
Both $f$ and $g_h$ vanish at every primitive $18$th root of unity, so $\omega_1$ and $\omega_2$ are roots of $\Delta_{K_h}$.
On the closed arc $2\pi/3\le\theta\le\pi$, we have $1+2\cos\theta\le0$, so both terms on the right of \eqref{eq:family-alexander-explicit} are nonnegative.
Any root on this arc must therefore be a root of $f=\Phi_6\Phi_{18}$, and $\omega_2$ is the only such root.
\end{proof}

\subsubsection{The local form and the half-jump}\label{subsec:family-jumps}

\pid{GB5-302}
To compute the half-jumps at $\omega_1$ and $\omega_2$, we examine the local form at each point of the open upper semicircle satisfying $\omega^9=-1$.
Write $\dot M_h=\dot M_{\gamma_h}$ and set $\Gamma_h(\omega)=\Omega(\omega)\dot M_h(\omega)$.
For a 3-braid, the skew-Hermitian matrix of Section~\ref{subsec:reduced-presentation} is
\[
\Omega(t)=\begin{pmatrix}t-t^{-1}&t^{-1}-1\\1-t&t-t^{-1}\end{pmatrix}.
\]

\begin{proposition}[Inertia of the local form and the half-jump]\label{prop:family-crossings}
\pid{GB5-026}
Let $h\ge1$, and suppose that $\omega=e^{i\theta}$ satisfies $0<\theta<\pi$ and $\omega^9=-1$.
The matrices $\Gamma_h(\omega)$ and $i\Omega(\omega)$ have the same numbers of positive and negative eigenvalues.
Moreover, $\sigma^{\mathrm{av}}_{K_h}(\omega)=\sigma_{K_h}(\omega)$ and
\[
j_{K_h}(\omega)=
\begin{cases}
-2 & (0<\theta<2\pi/3),\\
 0 & (2\pi/3<\theta<\pi).
\end{cases}
\]
\end{proposition}

\begin{proof}
\pid{GB5-025}
We evaluate all matrices at $\omega$.
For $k=\pm9$, we have $(-\omega)^k=1$, so \eqref{eq:generator-powers} gives $M_u^k=I_2$.
When we differentiate the same formula along $t=\omega e^{is}$, the coefficient of the derivative of $\Pi_u$ vanishes at $s=0$, leaving $ik\Pi_u$.
Since $\omega^{18h}=1$, equation~\eqref{eq:family-burau} gives
\[
M_h=I_2,\qquad \dot M_h=9i(2hI_2+\Pi_b-\Pi_a).
\]

\pid{GB5-203}
Since $\Pi_b-\Pi_a=(M_a-M_b)/(1+\omega)$, the matrices of the generators give
$\operatorname{tr}(\Pi_b-\Pi_a)=\operatorname{tr}\bigl(\Omega(\Pi_b-\Pi_a)\bigr)=0$.
It follows that
\[
\det(2hI_2+\Pi_b-\Pi_a)
=4h^2+\frac{\det(M_a-M_b)}{(1+\omega)^2}
=4h^2-\frac{1+2\cos\theta}{2+2\cos\theta}>0.
\]
The last inequality holds because the fraction is $1-1/(2+2\cos\theta)<1$.
Thus $\dot M_h$ is invertible, and since $\omega^3\ne1$, Theorem~\ref{thm:regular-points}(4) applies.
Theorem~\ref{thm:regular-points}(2) also gives $\operatorname{ord}_\omega\Delta_{K_h}=\dim V_\omega=2$.
The matrix $\Gamma_h/9=i\Omega(2hI_2+\Pi_b-\Pi_a)$ is Hermitian. Its determinant is a positive multiple of $\det(i\Omega)$, and its trace is $2h$ times $\operatorname{tr}(i\Omega)$.
Thus the two-by-two matrices $\Gamma_h$ and $i\Omega$ have the same inertia.

\pid{GB5-027}
The diagonal entries of $i\Omega$ are $-2\sin\theta$, and its determinant is $(2-2\cos\theta)(1+2\cos\theta)$.
It is therefore negative definite for $0<\theta<2\pi/3$ and indefinite for $2\pi/3<\theta<\pi$.
The assertions about the half-jump and the averaged signature now follow from Theorem~\ref{thm:regular-points}(3).
\end{proof}

\subsubsection{Signature values and the maximum signature}\label{subsec:family-values}

\pid{GB5-303}
The signature at $-1$ determines its value on the entire closed arc $2\pi/3\le\theta\le\pi$.
On the rest of the upper semicircle we use the bound of Gambaudo and Ghys.

\begin{proposition}[The signature on the closed arc]\label{prop:root-signatures}
\pid{GB5-030}
For each integer $h\ge1$, we have $\sigma_{K_h}(e^{i\theta})=-24h$ whenever $2\pi/3\le\theta\le\pi$.
In particular, $\sigma^{\mathrm{av}}_{K_h}(\omega_2)=-24h$.
\end{proposition}

\begin{proof}
\pid{GB2-025}
Applying Erle's formula~\cite[Theorem~2.6(iv)]{Erle} to $\gamma_h=c^{6h}a^{-9}b^9$, where $c=(ab)^3$ is the full twist, gives $\sigma_{K_h}(-1)=9-9-4(6h)=-24h$.
By Lemma~\ref{lem:indefinite-roots}, the only root of the Alexander polynomial on the closed arc is $\omega_2$.
By Proposition~\ref{prop:family-crossings}, $j_{K_h}(\omega_2)=0$ and the signature at $\omega_2$ equals its averaged value.
Thus both one-sided limits agree with the value at $\omega_2$. Since the signature is locally constant away from the roots, it equals $-24h$ on the whole closed arc.
\end{proof}

\begin{proposition}[The maximum signature]\label{prop:maximum-signature}
\pid{GB5-304}
For each integer $h\ge1$, if $0<\theta<2\pi/3$ and $\Delta_{K_h}(e^{i\theta})\ne0$, then
$-24h\le\sigma_{K_h}(e^{i\theta})\le0$.
Consequently, $\widehat\sigma(K_h)=24h$.
\end{proposition}

\begin{proof}
\pid{GB5-208}
Fix $0<\theta<2\pi/3$ and put $\omega=e^{i\theta}$.
The exponent sum of $\gamma_h$ is $36h$. If $\omega$ is a root of unity of order coprime to $3$, the bound of Gambaudo and Ghys~\cite[Corollary~4.4]{GG} gives
\begin{equation}\label{eq:gg-definite}
\Bigl|\sigma_{K_h}(\omega)+\frac{36h\theta}{\pi}\Bigr|\le2.
\end{equation}
Such roots of unity are dense, so local constancy extends \eqref{eq:gg-definite} to every nonroot of $\Delta_{K_h}$ on this arc (see also~\cite[proof of Theorem~3.2]{BLMT}). For the Meyer cocycle formula in this range, see~\cite[Corollaries~2.20 and~2.21]{CC}.

\pid{GB5-033}
At such a nonroot, $0<36h\theta/\pi<24h$ gives $-24h-2<\sigma_{K_h}(\omega)<2$.
Since the signature is even there, it lies in $[-24h,0]$.
Proposition~\ref{prop:root-signatures}, conjugation symmetry, and $\sigma_{K_h}(1)=0$ now give $|\sigma_{K_h}|\le24h$ at every nonroot on $S^1$. Equality holds at $-1$, a nonroot by Lemma~\ref{lem:indefinite-roots}.
\end{proof}

\subsection{The topological 4-genus}\label{subsec:family-genus}

\subsubsection{A lower bound from Livingston's inequality}\label{subsec:genus-lower-bound}

\begin{proposition}[Lower bound for the genus]\label{prop:genus-lower-bound}
\pid{GB5-307}
For every integer $h\ge1$, we have $g_4^{\mathrm{top}}(K_h)\ge12h+1$.
\end{proposition}

\begin{proof}
\pid{GB2-018}
Livingston derives his bound~\cite[Corollary~21]{L20} from a result of Taylor~\cite{Tay}. Since Taylor's result holds for locally flat surfaces~\cite[Section~1.5]{FeL}, the bound also applies to the topological 4-genus.

\pid{GB5-034}
Both $\omega_1$ and $\omega_2$ are roots of $\Phi_{18}$, which is irreducible over $\mathbb Q$.
Livingston's bound takes separate maxima of $|j_{K_h}|$ and $|\sigma^{\mathrm{av}}_{K_h}|$ over these two roots. Thus Propositions~\ref{prop:family-crossings} and~\ref{prop:root-signatures} give
\begin{equation}\label{eq:livingston}
 2g_4^{\mathrm{top}}(K_h)
 \ge |j_{K_h}(\omega_1)|+|\sigma^{\mathrm{av}}_{K_h}(\omega_2)|
 =2+24h.
\end{equation}
Hence $g_4^{\mathrm{top}}(K_h)\ge12h+1$.
\end{proof}

\subsubsection{An upper bound from null-homologous twists}\label{subsec:upper-bound}

\pid{GB5-035}
Let $D\subset S^3$ be an embedded disk whose interior meets a knot $K\subset S^3$ transversely and whose boundary is disjoint from $K$.
If $D$ has algebraic intersection number zero with $K$, then $\pm1$ surgery on $\partial D$ with respect to the disk framing changes $K$ by a \emph{null-homologous twist}.
The \emph{untwisting number} $\mathrm{tu}(K)$ is the least number of such twists needed to turn $K$ into the unknot~\cite{BBL,BLMT}.
Since $g_4^{\mathrm{top}}(K)\le\mathrm{tu}(K)$, an upper bound for $\mathrm{tu}(K_h)$ also bounds the genus from above~\cite{McC,FeL,BBL,BLMT}.

\begin{proposition}[Upper bound for the untwisting number]\label{prop:untwisting}
\pid{GB5-036}
For every integer $h\ge1$, we have $\mathrm{tu}(K_h)\le12h+1$.
\end{proposition}

\begin{proof}
\pid{GB5-037}
Two twists turn $c^2=(ab)^6$ into $a^6$~\cite[proof of Lemma~5, Figure~1]{BBL}.
Applying this move to each copy of $c^2$ in $\gamma_h=c^{6h-4}\,c^2\,c^2\,a^{-9}b^9$ turns $K_h$ into the closure of $c^{6h-4}a^3b^9$ in four twists.

\pid{GB5-215}
Set $\ell=6h-4$.
Cyclically moving the last $b$ in $c^\ell a^3b^9$ to the front and using the centrality of $c$ gives $c^\ell ba^3b^8=(ba)^{3\ell+1}a^2b^8$.
This is in Xu normal form~\cite{Xu} because $(3\ell+1)+2\equiv0\bmod 3$ and $(2,8)$ is lexicographically least among its cyclic permutations~\cite[Lemma~2.3]{BLMT}.
It follows from~\cite[Example~4.3]{BLMT} that the untwisting number of its closure is $2\ell+(2+8)/2=2\ell+5$.
Adding the first four twists gives $\mathrm{tu}(K_h)\le4+(2\ell+5)=12h+1$.
\end{proof}

\begin{proof}[Proof of Theorem~\ref{thm:application}]
\pid{GB5-213}
Propositions~\ref{prop:genus-lower-bound} and~\ref{prop:untwisting} give
\[
12h+1\le g_4^{\mathrm{top}}(K_h)\le\mathrm{tu}(K_h)\le12h+1.
\]
Since $\widehat\sigma(K_h)=24h$ by Proposition~\ref{prop:maximum-signature}, the genus exceeds the signature bound by $1$.
The knots $K_h$ are pairwise distinct because they have different maximum signatures.
\end{proof}

\subsection{The gap between the genus and the signature bound}\label{subsec:family-discussion}

\pid{GB5-501}
For a knot $K$ that is the closure of a 3-braid, Livingston's bound can improve the lower bound from the maximum signature by at most $1$.
Indeed, $|j_K(\omega)|\le2$ by Section~\ref{subsec:jump-formula-scope}, and $|\sigma_K^{\mathrm{av}}(\omega)|\le\widehat\sigma(K)$, so the lower bound in~\cite[Corollary~21]{L20} is at most $\widehat\sigma(K)/2+1$.

\pid{GB5-502}
On the upper semicircle, the roots $\omega_1,\omega_2$ of $\Phi_{18}$ lie on opposite sides of the primitive cube root $e^{2\pi i/3}$, where $i\Omega(e^{i\theta})$ changes from negative definite to indefinite as $\theta$ increases.
On the negative definite arc, Proposition~\ref{prop:family-crossings} gives $|j_{K_h}(\omega_1)|=2$.
On the indefinite arc the only root of $\Delta_{K_h}$ is $\omega_2$. Since the jump there vanishes, $\sigma^{\mathrm{av}}_{K_h}(\omega_2)=\sigma_{K_h}(-1)=-24h$.
These two roots give the full improvement of $1$ in \eqref{eq:livingston}.

\pid{GB5-503}
At the root $\omega=e^{\pi i/3}$ of $\Phi_6$, Proposition~\ref{prop:family-crossings} also gives $j_{K_h}(\omega)=-2$.
Taking limits through nonroots in \eqref{eq:gg-definite} gives $\sigma_{K_h}^{\pm}(\omega)\in[-12h-2,-12h+2]$. The two limits differ by $4$, so their average is $-12h$.
At $\bar\omega$ the half-jump changes sign and the average is unchanged. Thus $\Phi_6$ gives the lower bound $(2+12h)/2=6h+1$.

\pid{GB5-500}
Under a condition on the exponents in the Xu normal form, Baader, Lewark, Misev, and Tru\"ol prove that $g_4^{\mathrm{top}}(K)\le|\sigma_K(-1)|/2+1$~\cite[Proposition~4.4]{BLMT}.
The knots $K_h$ attain this upper bound, although they fall outside the hypotheses of that proposition.
To see this, set $\delta=ba$ and $x=a^{-1}ba$. Since $b^{-1}=a\delta^{-1}$ and $\delta^{-1}(a,b,x)\delta=(b,x,a)$, we have $b^{-3}=abx\,\delta^{-3}$. As $\delta^3=c$ is central,
\[
\delta^{-1}\gamma_h\delta=\delta^{18h}b^{-9}x^9=\delta^{18h-9}(abx)^2abx^{10}.
\]
In $(abx)^2abx^{10}$, the first eight exponents are $1$ and the ninth is $10$. This sequence is therefore lexicographically least among its cyclic permutations.
Since $(18h-9)+9\equiv0\bmod3$, the right-hand side is in Xu normal form~\cite[Lemma~2.3]{BLMT}.
The equality $|j_{K_h}(\omega_1)|=2$ and the bound in Section~\ref{subsec:jump-formula-scope} show that $K_h$ has braid index exactly $3$.
Changing the 3-braid representative changes the exponent sequence of the Xu normal form at most by reversal and cyclic permutation~\cite[Corollary~2.5 and its proof]{BLMT}.
Thus the Xu normal form of every 3-braid representative of $K_h$ contains an exponent $1$, whereas the hypothesis requires every exponent to be at least $2$.

\pid{GB5-505}
It remains open whether the topological 4-genus of every positive 3-braid knot $K$ satisfies
\[
g_4^{\mathrm{top}}(K)\le\frac{\widehat\sigma(K)}2+1.
\]
To establish a gap of $2$ or more, one would need a lower bound stronger than Livingston's.

\bibliographystyle{amsplain}
\bibliography{references}

@article{G,
  author = {David M. Goldschmidt},
  title = {{Classical link invariants and the Burau representation}},
  journal = {Pacific J. Math.},
  volume = {144},
  year = {1990},
  pages = {277--292},
  url = {https://msp.org/pjm/1990/144-2/pjm-v144-n2-p06-s.pdf}
}

@article{Fox,
  author = {Ralph H. Fox},
  title = {{Free differential calculus. I. Derivation in the free group ring}},
  journal = {Ann. of Math. (2)},
  volume = {57},
  number = {3},
  year = {1953},
  pages = {547--560},
  doi = {10.2307/1969736}
}

@book{Lic,
  author = {W. B. Raymond Lickorish},
  title = {{An Introduction to Knot Theory}},
  series = {Graduate Texts in Mathematics},
  volume = {175},
  publisher = {Springer-Verlag},
  address = {New York},
  year = {1997},
  doi = {10.1007/978-1-4612-0691-0}
}

@book{Bro,
  author = {Kenneth S. Brown},
  title = {{Cohomology of Groups}},
  series = {Graduate Texts in Mathematics},
  volume = {87},
  publisher = {Springer-Verlag},
  address = {New York},
  year = {1994},
  note = {Corrected reprint of the 1982 edition},
  doi = {10.1007/978-1-4684-9327-6}
}

@book{Bir,
  author = {Joan S. Birman},
  title = {{Braids, Links, and Mapping Class Groups}},
  series = {Annals of Mathematics Studies},
  volume = {82},
  publisher = {Princeton University Press},
  address = {Princeton, NJ},
  year = {1974},
  doi = {10.1515/9781400881420}
}

@article{FP,
  author = {Stefan Friedl and Mark Powell},
  title = {{A calculation of Blanchfield pairings of 3-manifolds and knots}},
  journal = {Moscow Math. J.},
  volume = {17},
  year = {2017},
  pages = {59--77},
  url = {https://arxiv.org/pdf/1512.04603v2},
  eprint = {1512.04603v2},
  archivePrefix = {arXiv}
}

@article{BF,
  author = {Maciej Borodzik and Stefan Friedl},
  title = {{The unknotting number and classical invariants, I}},
  journal = {Algebr. Geom. Topol.},
  volume = {15},
  year = {2015},
  pages = {85--135},
  url = {https://msp.org/agt/2015/15-1/agt-v15-n1-p04-s.pdf}
}

@article{MP,
  author = {Allison N. Miller and Mark Powell},
  title = {{Symmetric chain complexes, twisted Blanchfield pairings, and knot concordance}},
  journal = {Algebr. Geom. Topol.},
  volume = {18},
  year = {2018},
  pages = {3425--3476},
  url = {https://arxiv.org/pdf/1709.08560},
  eprint = {1709.08560},
  archivePrefix = {arXiv}
}

@article{Tro62,
  author = {H. F. Trotter},
  title = {{Homology of group systems with applications to knot theory}},
  journal = {Ann. of Math. (2)},
  volume = {76},
  year = {1962},
  pages = {464--498}
}

@article{Tro73,
  author = {H. F. Trotter},
  title = {{On S-equivalence of Seifert matrices}},
  journal = {Invent. Math.},
  volume = {20},
  year = {1973},
  pages = {173--207},
  url = {https://webhomes.maths.ed.ac.uk/~v1ranick/papers/trotters.pdf}
}

@article{Kea,
  author = {Cherry Kearton},
  title = {{Blanchfield duality and simple knots}},
  journal = {Trans. Amer. Math. Soc.},
  volume = {202},
  year = {1975},
  pages = {141--160},
  url = {https://webhomes.maths.ed.ac.uk/~v1ranick/papers/kearblan.pdf}
}

@article{Kea79,
  author = {C. Kearton},
  title = {{Signatures of knots and the free differential calculus}},
  journal = {Quart. J. Math. Oxford (2)},
  volume = {30},
  year = {1979},
  pages = {157--182},
  url = {https://webhomes.maths.ed.ac.uk/~v1ranick/papers/kearsign.pdf}
}

@article{Mou,
  author = {Delphine Moussard},
  title = {{Rational Blanchfield forms, S-equivalence, and null LP-surgeries}},
  journal = {Bull. Soc. Math. France},
  volume = {143},
  year = {2015},
  pages = {403--431},
  url = {https://www.numdam.org/item/10.24033/bsmf.2693.pdf}
}

@article{Bl,
  author = {Richard C. Blanchfield},
  title = {{Intersection theory of manifolds with operators with applications to knot theory}},
  journal = {Ann. of Math. (2)},
  volume = {65},
  year = {1957},
  pages = {340--356},
  url = {https://webhomes.maths.ed.ac.uk/~v1ranick/papers/blanch2.pdf}
}

@article{Sq,
  author = {Craig C. Squier},
  title = {{The Burau representation is unitary}},
  journal = {Proc. Amer. Math. Soc.},
  volume = {90},
  year = {1984},
  pages = {199--202},
  url = {https://doi.org/10.1090/S0002-9939-1984-0727232-8},
  doi = {10.1090/S0002-9939-1984-0727232-8}
}

@phdthesis{B,
  author = {Maxime Bourrigan},
  title = {{Quasimorphismes sur les groupes de tresses et forme de Blanchfield}},
  school = {{\'E}cole normale sup{\'e}rieure de Lyon},
  year = {2013},
  url = {https://www.bourrigan.fr/these-bourrigan.pdf}
}

@article{CG,
  author = {Ga{\"e}l Collinet and Pierre Guillot},
  title = {{A link invariant with values in the Witt ring}},
  journal = {Quantum Topol.},
  volume = {5},
  year = {2014},
  pages = {259--287},
  url = {https://ems.press/content/serial-article-files/36791?nt=1}
}

@article{GG,
  author = {Jean-Marc Gambaudo and {\'E}tienne Ghys},
  title = {{Braids and signatures}},
  journal = {Bull. Soc. Math. France},
  volume = {133},
  year = {2005},
  pages = {541--579},
  url = {https://www.numdam.org/article/BSMF_2005__133_4_541_0.pdf}
}

@article{CC,
  author = {David Cimasoni and Anthony Conway},
  title = {{Coloured tangles and signatures}},
  journal = {Math. Proc. Cambridge Philos. Soc.},
  volume = {164},
  year = {2018},
  pages = {493--530},
  url = {https://arxiv.org/pdf/1507.07818v3},
  eprint = {1507.07818v3},
  archivePrefix = {arXiv}
}

@article{FaL,
  author = {Michael S. Farber and Jerome P. Levine},
  title = {{Jumps of the eta-invariant}},
  journal = {Math. Z.},
  volume = {223},
  year = {1996},
  pages = {197--246},
  url = {https://webhomes.maths.ed.ac.uk/~v1ranick/papers/farber8.pdf}
}

@article{Lev,
  author = {Jerome P. Levine},
  title = {{Metabolic and hyperbolic forms from knot theory}},
  journal = {J. Pure Appl. Algebra},
  volume = {58},
  year = {1989},
  pages = {251--260},
  url = {https://webhomes.maths.ed.ac.uk/~v1ranick/papers/levineform.pdf}
}

@article{BCP-I,
  author = {Maciej Borodzik and Anthony Conway and Wojciech Politarczyk},
  title = {{Twisted Blanchfield pairings and twisted signatures I: Algebraic background}},
  journal = {Linear Algebra Appl.},
  volume = {655},
  year = {2022},
  pages = {236--290},
  url = {https://arxiv.org/pdf/2111.10632v2},
  eprint = {2111.10632v2},
  archivePrefix = {arXiv}
}

@article{Lev69,
  author = {Jerome P. Levine},
  title = {{Invariants of knot cobordism}},
  journal = {Invent. Math.},
  volume = {8},
  year = {1969},
  pages = {98--110},
  url = {https://doi.org/10.1007/BF01404613},
  doi = {10.1007/BF01404613},
  note = {Addendum, p.~355}
}

@article{Tri,
  author = {A. G. Tristram},
  title = {{Some cobordism invariants for links}},
  journal = {Proc. Cambridge Philos. Soc.},
  volume = {66},
  year = {1969},
  pages = {251--264},
  url = {https://webhomes.maths.ed.ac.uk/~v1ranick/papers/tristram.pdf}
}

@incollection{Tay,
  author = {Laurence R. Taylor},
  title = {{On the genera of knots}},
  editor = {Fenn, R.},
  booktitle = {{Topology of Low-Dimensional Manifolds}},
  series = {Lecture Notes in Mathematics},
  volume = {722},
  publisher = {Springer},
  year = {1979},
  pages = {144--154},
  url = {https://doi.org/10.1007/BFb0063196},
  doi = {10.1007/BFb0063196}
}

@article{FeL,
  author = {Peter Feller and Lukas Lewark},
  title = {{On classical upper bounds for slice genera}},
  journal = {Selecta Math.},
  volume = {24},
  year = {2018},
  pages = {4885--4916},
  url = {https://arxiv.org/pdf/1611.02679v3},
  eprint = {1611.02679v3},
  archivePrefix = {arXiv}
}

@article{L20,
  author = {Charles Livingston},
  title = {{Signature invariants related to the unknotting number}},
  journal = {Pacific J. Math.},
  volume = {305},
  year = {2020},
  pages = {229--250},
  doi = {10.2140/pjm.2020.305.229},
  eprint = {1710.10530v2},
  archivePrefix = {arXiv}
}

@article{BBL,
  author = {Sebastian Baader and Ian Banfield and Lukas Lewark},
  title = {{Untwisting 3-strand torus knots}},
  journal = {Bull. London Math. Soc.},
  volume = {52},
  year = {2020},
  pages = {429--436},
  url = {https://arxiv.org/pdf/1909.01003v2},
  eprint = {1909.01003v2},
  archivePrefix = {arXiv}
}

@article{BLMT,
  author = {Sebastian Baader and Lukas Lewark and Filip Misev and Paula Tru{\"o}l},
  title = {{3-braid knots with maximal 4-genus}},
  journal = {Trans. Amer. Math. Soc. Ser. B},
  volume = {11},
  year = {2024},
  pages = {600--621},
  url = {https://arxiv.org/pdf/2303.11918v2},
  eprint = {2303.11918v2},
  archivePrefix = {arXiv}
}

@book{BHS11,
  author = {Ronald Brown and Philip J. Higgins and Rafael Sivera},
  title = {{Nonabelian Algebraic Topology: Filtered Spaces, Crossed Complexes, Cubical Homotopy Groupoids}},
  series = {EMS Tracts in Mathematics},
  volume = {15},
  publisher = {European Mathematical Society},
  address = {Z{\"u}rich},
  year = {2011},
  doi = {10.4171/083}
}

@article{P,
  author = {Mark Powell},
  title = {{The four-genus of a link, Levine--Tristram signatures and satellites}},
  journal = {J. Knot Theory Ramifications},
  volume = {26},
  year = {2017},
  pages = {1740008},
  number = {2},
  url = {https://arxiv.org/pdf/1605.06833v3},
  eprint = {1605.06833v3},
  archivePrefix = {arXiv}
}

@misc{YanagidaIAR26,
  author = {Yanagida, Koki},
  title = {{Identities among Relations for Rational Dehn Fillings of Link Exteriors}},
  howpublished = {\href{https://arxiv.org/abs/2611.37345}{arXiv:2611.37345}},
  year = {2026},
  eprint = {2611.37345},
  archivePrefix = {arXiv},
  primaryClass = {math.GT}
}

@incollection{McC,
  author = {Duncan McCoy},
  title = {{Null-homologous twisting and the algebraic genus}},
  booktitle = {{2019--20 MATRIX Annals}},
  series = {MATRIX Book Series},
  volume = {4},
  publisher = {Springer},
  address = {Cham},
  year = {2021},
  pages = {147--165},
  doi = {10.1007/978-3-030-62497-2_7},
  url = {https://arxiv.org/pdf/1908.04043},
  eprint = {1908.04043v1},
  archivePrefix = {arXiv}
}

@incollection{ConSurvey,
  author = {Anthony Conway},
  title = {{The Levine--Tristram signature: a survey}},
  booktitle = {{2019--20 MATRIX Annals}},
  series = {MATRIX Book Series},
  volume = {4},
  publisher = {Springer},
  address = {Cham},
  year = {2021},
  pages = {31--56},
  doi = {10.1007/978-3-030-62497-2_2},
  url = {https://arxiv.org/abs/1903.04477}
}

@book{Hill,
  author = {Jonathan Hillman},
  title = {{Algebraic Invariants of Links}},
  edition = {2nd},
  series = {Series on Knots and Everything},
  volume = {52},
  publisher = {World Scientific},
  year = {2012},
  doi = {10.1142/8493}
}

@article{Xu,
  author = {P. J. Xu},
  title = {{The genus of closed 3-braids}},
  journal = {J. Knot Theory Ramifications},
  volume = {1},
  number = {3},
  year = {1992},
  pages = {303--326},
  doi = {10.1142/S0218216592000185}
}

@article{Lev77,
  author = {Jerome Levine},
  title = {{Knot modules. I}},
  journal = {Trans. Amer. Math. Soc.},
  volume = {229},
  year = {1977},
  pages = {1--50}
}

@article{Erle,
  author = {Dieter Erle},
  title = {{Calculation of the signature of a 3-braid link}},
  journal = {Kobe J. Math.},
  volume = {16},
  number = {2},
  year = {1999},
  pages = {161--175},
  url = {https://hdl.handle.net/20.500.14094/E0003685}
}
\end{document}